\documentclass[11pt]{article}
\usepackage{needspace}
\usepackage{microtype}
\usepackage[margin=1in]{geometry}
\usepackage{amsmath,amssymb,amsthm,mathtools}
\usepackage{etoolbox}

\AtBeginEnvironment{proposition}{\needspace{5\baselineskip}}
\AtBeginEnvironment{lemma}{\needspace{5\baselineskip}}
\AtBeginEnvironment{theorem}{\needspace{5\baselineskip}}
\AtBeginEnvironment{corollary}{\needspace{5\baselineskip}}
\AtBeginEnvironment{remark}{\needspace{4\baselineskip}}

\usepackage[colorlinks=true,linkcolor=blue,citecolor=blue,urlcolor=blue]{hyperref}
\hypersetup{pdfauthor={Zhaoyang Yuan and Yong Xia},pdftitle={Nonsymmetric Orthogonal Trace Optimization: Strong NP-Hardness and a Sharp Two-Thirds Range Guarantee}}
\newtheorem{theorem}{Theorem}[section]
\newtheorem{lemma}[theorem]{Lemma}
\newtheorem{proposition}[theorem]{Proposition}
\newtheorem{corollary}[theorem]{Corollary}
\theoremstyle{remark}
\newtheorem{remark}[theorem]{Remark}

\newcommand{\R}{\mathbb R}
\newcommand{\On}{\mathcal O(n)}
\newcommand{\tr}{\operatorname{tr}}
\newcommand{\Diag}{\operatorname{Diag}}
\newcommand{\vecop}{\operatorname{vec}}
\newcommand{\ip}[2]{\langle #1,#2\rangle}

\title{Nonsymmetric Orthogonal Trace Optimization:\\
Strong NP-Hardness and a Sharp Two-Thirds Range Guarantee}
\author{Zhaoyang Yuan and Yong Xia\thanks{Corresponding author (\href{mailto:yxia@buaa.edu.cn}{\texttt{yxia@buaa.edu.cn}}).}\\[3pt]
\small School of Mathematical Sciences, Beihang University, Beijing 100191, China}
\date{\normalsize December 29, 2026}
\begin{document}
\maketitle
\vspace{-1em}
\begin{abstract}
We study the maximization of $\tr(AXBX^\top)$ over the real orthogonal group, where $A$ and $B$ are real square matrices of the same order.
Decomposing $A$ and $B$ into their symmetric and skew-symmetric parts yields a sum of two trace terms that can be maximized separately by spectral methods.
If either matrix is symmetric, the skew-symmetric term vanishes and eigenvalue rearrangement gives the exact maximum.
When both matrices are nonsymmetric, we prove strong NP-hardness by a reduction from unweighted Max-Cut.
We then develop a deterministic spectral algorithm that uses the method of conditional expectations to select a maximizer of each term.
The algorithm returns the candidate with the larger value of the original objective.
We prove that the algorithm achieves at least $2/3$ of the maximum possible improvement over the minimum feasible value.
The same guarantee holds when the minimum and maximum objective values are taken over the standard semidefinite relaxation with both row and column orthogonality constraints.
The algorithm does not require solving this relaxation.
Finally, we construct a family of pairs of nonsymmetric $4\times4$ matrices for which both approximation ratios approach $2/3$ simultaneously.
This remains true even if we maximize the original objective over the union of the two sets of maximizers.
Thus $2/3$ is sharp under both measures for the class of algorithms that return a maximizer of either term.
\end{abstract}



\section{Introduction}

For a positive integer $n$ and matrices $A,B\in\R^{n\times n}$, consider the problem
\begin{equation}\label{P}
 \begin{aligned}
 p_+&=\max_{X\in\On} f(X),\qquad f(X)=\tr(AXBX^\top),\\
 \On&=\{X\in\R^{n\times n}:X^\top X=I_n\}.
 \end{aligned}
\end{equation}
Write $p_-=\min_{X\in\On} f(X)$. Both extrema are attained since $\On$ is compact and $f$ is continuous.

By the orthogonal invariance of the Frobenius norm,
\begin{equation}\label{procrustes}
 \|A^\top-XBX^\top\|_F^2=\|A\|_F^2+\|B\|_F^2-2f(X).
\end{equation}
Thus, problem~\eqref{P} is equivalent to finding a matrix orthogonally similar to $B$ that minimizes the Frobenius distance to $A^\top$.
This is a special case of the two-sided orthogonal Procrustes problem in which the same orthogonal transformation is used on both sides~\cite{Schonemann1968}.
In dynamical similarity analysis, Ostrow et al.~\cite{Ostrow2023} and Behrad et al.~\cite{Behrad2026} use this formulation to compare linear evolution operators up to an orthogonal change of coordinates.

In quadratic assignment, replacing the permutation constraint with an orthogonality constraint gives a continuous relaxation~\cite{AW2000,HRW1992}.
For a purely quadratic objective, this relaxation takes the form~\eqref{P}.
Sahai et al.~\cite{Sahai2019} studied a continuous relaxation of the traveling salesman problem in which a trace function of the same form is minimized over the orthogonal group.

When $A$ and $B$ are symmetric, Theobald's trace inequality~\cite{Theobald1975} yields an exact solution to~\eqref{P} by eigenvalue rearrangement.
Anstreicher and Wolkowicz~\cite[Theorem~3.2]{AW2000} further established a zero duality gap for the Lagrangian relaxation incorporating both the column orthogonality constraints $X^\top X=I_n$ and the row orthogonality constraints $XX^\top=I_n$.

In fact, symmetry of either matrix suffices to reduce~\eqref{P} to the symmetric case.
To see this, decompose $A$ and $B$ into their symmetric and skew-symmetric parts,
\begin{equation}\label{decomp}
 A=H+S,\quad B=K+T,\qquad H^\top=H,\quad K^\top=K,\quad S^\top=-S,\quad T^\top=-T.
\end{equation}
Since symmetric and skew-symmetric matrices are orthogonal with respect to the Frobenius inner product, the cross terms vanish, giving
\begin{equation}\label{split}
 f(X)=s(X)+k(X),\qquad s(X)=\tr(HXKX^\top),\quad k(X)=\tr(SXTX^\top).
\end{equation}
If either $A$ or $B$ is symmetric, then $k$ vanishes identically and~\eqref{P} reduces to maximizing $s$.

Hadley, Rendl, and Wolkowicz~\cite{HRW1992} used the decomposition in~\eqref{split} to obtain a Hermitian formulation of the nonsymmetric quadratic assignment problem, thereby extending eigenvalue bounds from the symmetric case.
In their study of the coupling between two isometric projections of matrices, Fraikin, Nesterov, and Van Dooren~\cite[Section~4.3]{FNV2008} used a related two-term decomposition.
They obtained a lower bound on the maximum by evaluating the full objective at a maximizer of one term.

When both $A$ and $B$ are nonsymmetric, spectral methods still give a maximizer of each component, but $s$ and $k$ need not have a common maximizer.
This observation raises two natural questions.
Can their sum be maximized in polynomial time?
What approximation guarantee can be obtained by restricting the choice of $X$ to maximizers of either component?

On the complexity side, Lai, Lim, and Tang~\cite[Theorem~3.1]{LLT2026} proved that maximizing a quadratic form over the Stiefel manifold is NP-hard even when the form depends only on the diagonal entries of the matrix variable.
Their reduction from Max-Cut also applies to square matrices, establishing the NP-hardness of general quadratic maximization over the orthogonal group.
Chen and Xia~\cite[Theorem~1.1]{CX2026} considered a variant of the symmetric case of~\eqref{P} with an additional linear term.
They proved that the problem is NP-hard even when $H$ and $K$ are diagonal and the coefficient matrix of the linear term has rank one.%
\footnote{Chen and Xia~\cite{CX2026} consider the minimization problem. Negating one symmetric coefficient matrix and the coefficient matrix of the linear term gives the equivalent maximization problem.}
Neither result directly settles the complexity of~\eqref{P}, whose objective consists of a single two-sided trace term with possibly nonsymmetric coefficient matrices.

On the approximation side, Nemirovski~\cite{Nemirovski2007} and So~\cite{So2009} developed approximation algorithms based on semidefinite relaxations for quadratic optimization under spectral norm constraints.
They also discussed applications to orthogonal relaxations of symmetric quadratic assignment problems.
For the maximization of a positive semidefinite quadratic form on the Stiefel manifold, Cory-Wright and Pauphilet~\cite[Theorem~3]{CWP2026} proposed a randomized rounding algorithm with a dimension-independent guarantee.
The expected objective value is at least one-third of the maximum over their semidefinite relaxation.%
\footnote{An equivalent bilinear formulation reduces this maximization problem to the noncommutative Grothendieck problem~\cite[Section~1.3]{CWP2026}. The algorithm of Naor, Regev, and Vidick~\cite{NRV2014} then gives an approximation factor arbitrarily close to $1/(2\sqrt 2)$ relative to the maximum of the quadratic form.}

For problem~\eqref{P}, an additive shift of the objective can change a multiplicative approximation ratio without affecting the set of optimal solutions.
Indeed, replacing $A$ by $A+cI_n$ adds $c\tr(B)$ to every feasible objective value.
If $\tr(B)\ne0$, we can choose $c$ so that the ratio of the minimum feasible value to the maximum is arbitrarily close to one, while the difference between them remains unchanged.

We therefore adopt the notion of differential approximation~\cite{AP2005}.
An algorithm has a \emph{range guarantee} of $\rho\in[0,1]$ if, for every instance, it returns a feasible matrix $\widehat X$ satisfying
\begin{equation}\label{range}
 f(\widehat X)-p_-\ge \rho(p_+-p_-).
\end{equation}
When $p_+>p_-$, this condition requires the algorithm to achieve at least a fraction $\rho$ of the maximum possible improvement over the minimum feasible value.
The guarantee is invariant under translations and positive rescalings of the objective.
If $p_+=p_-$, every feasible matrix satisfies~\eqref{range}.

Replacing $p_-$ and $p_+$ in~\eqref{range} by the minimum $L$ and maximum $U$ of the standard semidefinite relaxation gives the corresponding range guarantee for the relaxation.
Since $p_+/U$ can be arbitrarily close to zero even when $p_+>0$ (Proposition~\ref{prop:raw}), no algorithm can guarantee a fixed positive fraction of $U$ on all such instances.
Relative to the full range $[L,U]$, however, the randomized rounding algorithm of Cory-Wright and Pauphilet~\cite{CWP2026} achieves a $1/3$ guarantee in expectation, as we show in Appendix~\ref{app:raw}.

\needspace{6\baselineskip}
Our main results are as follows.

First, we prove that problem~\eqref{P} is strongly NP-hard by a reduction from unweighted Max-Cut.
In this reduction, $B=B_n$ depends only on the dimension $n$.
Linear optimization over the convex hull of the orthogonal similarity orbit of $B_n$ is therefore strongly NP-hard as $n$ varies.
The same reduction shows that maximizing $f$ remains strongly NP-hard when $X$ is required to maximize at least one of $s$ and $k$.

Second, we give a deterministic spectral algorithm with a $2/3$ guarantee relative to both the feasible range and the range of the standard semidefinite relaxation.
Using the method of conditional expectations, the algorithm selects one maximizer of each component in~\eqref{split} and returns the one with the larger value of $f$.
The algorithm does not require solving a semidefinite program.

Finally, we show that $2/3$ is the best uniform guarantee under either measure for algorithms that return a maximizer of $s$ or $k$.
We construct a family of pairs of nonsymmetric $4\times4$ matrices for which both ratios approach $2/3$ simultaneously, even when we choose the component maximizer with the largest value of $f$.

We use the standard bit model for the hardness results and the real arithmetic model for the analysis of the spectral algorithm.
Given the exact spectral decompositions in Lemma~\ref{lem:components}, the algorithm requires $O(n^3)$ arithmetic operations and comparisons.

We have formally verified key steps in our proofs using Lean~4.%
\footnote{See \href{https://github.com/ailiniwagawaga/nonsymmetric-orthogonal-trace-lean/tree/cdfcb291ff95906898640192e22880aebaf6ad83}{\texttt{github.com/ailiniwagawaga/nonsymmetric-orthogonal-trace-lean}} (commit~\texttt{cdfcb291}) for the Lean source files, the scope of the formalization, and instructions for checking the proofs.}

\section{Spectral extrema and semidefinite bounds}\label{sec:spectral}

By~\eqref{split}, the sum of the component maxima gives an upper bound on $p_+$, and the sum of the component minima gives a lower bound on $p_-$.
In this section, we show that both bounds remain valid for the semidefinite relaxation of~\eqref{P}.
We take empty sums to be zero and write
\begin{equation}\label{uv}
 u=\max_{X\in\On}s(X),\qquad \ell=\min_{X\in\On}s(X),\qquad v=\max_{X\in\On}k(X).
\end{equation}

\begin{lemma}[Component extrema]\label{lem:components}
Let $h_1\ge\cdots\ge h_n$ and $\kappa_1\ge\cdots\ge\kappa_n$ be the eigenvalues of $H$ and $K$, respectively. Then
\begin{equation}\label{symextrema}
 u=\sum_{i=1}^n h_i\kappa_i,\qquad
 \ell=\sum_{i=1}^n h_i\kappa_{n+1-i}.
\end{equation}
Let $\alpha_1\ge\cdots\ge\alpha_m\ge0$ and $\beta_1\ge\cdots\ge\beta_m\ge0$ be the parameters in the real skew-symmetric canonical forms of $S$ and $T$, respectively, where $m=\lfloor n/2\rfloor$. Then
\begin{equation}\label{skewextrema}
 v=2\sum_{i=1}^m\alpha_i\beta_i,\qquad
 \min_{X\in\On}k(X)=-v.
\end{equation}
For each extremum, the corresponding spectral decompositions yield an explicit orthogonal matrix that attains it.
\end{lemma}
\begin{proof}
Choose orthogonal matrices $P,Q$ such that $P^\top HP=\Diag(h_1,\ldots,h_n)$ and $Q^\top KQ=\Diag(\kappa_1,\ldots,\kappa_n)$.
Setting $Y=P^\top XQ=(y_{ij})$, we obtain $s(X)=\sum_{i,j}h_i\kappa_jy_{ij}^2$.
Since $(y_{ij}^2)$ is doubly stochastic, it is a convex combination of permutation matrices~\cite{HornJohnson2013}.
By the rearrangement inequality, each permutation sum lies between the two values in~\eqref{symextrema}.
The maximum and minimum are attained when $Y$ is the identity matrix and the reversal permutation matrix, respectively.

Let $J_2=\left(\begin{smallmatrix}0&-1\\1&0\end{smallmatrix}\right)$.
By the real canonical form theorem for skew-symmetric matrices~\cite{HornJohnson2013}, there exist orthogonal matrices $P_S,Q_T$ such that
\[
 P_S^\top SP_S=\bigoplus_{i=1}^{m}\alpha_iJ_2,\qquad
 Q_T^\top TQ_T=\bigoplus_{i=1}^{m}\beta_iJ_2,
\]
with an additional $1\times1$ zero block in each direct sum if $n$ is odd.
Since $J_2$ is orthogonal, both singular values of $\gamma J_2$ equal $\gamma$ for $\gamma\ge0$.
Moreover, $XTX^\top$ has the same singular values as $T$, so von Neumann's trace inequality~\cite{HornJohnson2013} gives $|k(X)|\le 2\sum_{i=1}^m\alpha_i\beta_i$.

Since $J_2^2=-I_2$, the lower bound is attained at $X=P_SQ_T^\top$.
Let $R=\Diag(1,-1,1,-1,\ldots)$ be of order $n$.
Reversing the sign of the second coordinate in each plane conjugates $J_2$ to $-J_2$, so the upper bound is attained at $X=P_SRQ_T^\top$.
This proves~\eqref{skewextrema}.
\end{proof}

To derive the semidefinite relaxation of~\eqref{P}, stack the columns of $X$ in a vector $x=\vecop(X)$. Then
\[
 f(X)=x^\top Cx=\ip{C}{xx^\top},\qquad
 C=\tfrac12(B^\top\otimes A+B\otimes A^\top),
\]
where $\ip{U}{V}=\tr(U^\top V)$.
Index the entries of $x$ by pairs $(i,j)$ so that $x_{(i,j)}=X_{ij}$, and set $W=xx^\top$.
In terms of $W$, the column and row orthogonality constraints $X^\top X=I_n$ and $XX^\top=I_n$ can be written as
\begin{equation}\label{SDPconstraints}
 \sum_{a=1}^n W_{(a,i),(a,j)}=\delta_{ij},\qquad
 \sum_{a=1}^n W_{(i,a),(j,a)}=\delta_{ij}
 \qquad(1\le i,j\le n),
\end{equation}
where $\delta_{ij}$ is the Kronecker delta.

Dropping the rank-one constraint gives the set $\mathcal W_n$ of all positive semidefinite matrices satisfying~\eqref{SDPconstraints}.
Define
\begin{equation}\label{SDPendpoints}
 U=\max_{W\in\mathcal W_n}\ip{C}{W},\qquad
 L=\min_{W\in\mathcal W_n}\ip{C}{W}.
\end{equation}

Every $W\in\mathcal W_n$ satisfies $\tr(W)=n$ by~\eqref{SDPconstraints}. Together with $W\succeq0$, this implies that $\mathcal W_n$ is bounded.
The set is also closed and nonempty, so both extrema in~\eqref{SDPendpoints} are attained.
Every orthogonal matrix yields a feasible rank-one matrix. Hence $L\le p_-\le p_+\le U$.

For square matrices, row and column orthogonality are equivalent.
Once the rank-one constraint is dropped, however, the two systems of linear equations in~\eqref{SDPconstraints} are generally no longer equivalent.
We use both systems to prove that the relaxation is exact for each component separately.

\begin{lemma}[Component bounds for the semidefinite relaxation]\label{lem:SDPbounds}
The endpoints defined in~\eqref{SDPendpoints} satisfy
\begin{equation}\label{SDPbounds}
 \ell-v\le L\le p_-\le p_+\le U\le u+v.
\end{equation}
Moreover, the semidefinite relaxation is exact for both the maximization and minimization of each component separately.
\end{lemma}
\begin{proof}
Given $W\in\mathcal W_n$, write $W=\sum_r\vecop(Z_r)\vecop(Z_r)^\top$ for a finite collection of matrices $Z_r\in\R^{n\times n}$.
By~\eqref{SDPconstraints} and the definition of $C$,
\begin{equation}\label{factors}
 \sum_r Z_r^\top Z_r=I_n,\qquad \sum_r Z_rZ_r^\top=I_n,\qquad
 \ip{C}{W}=\sum_r \bigl(s(Z_r)+k(Z_r)\bigr).
\end{equation}

Conversely, any finite collection satisfying the first two identities in~\eqref{factors} yields a feasible $W$.
For arbitrary $P,Q\in\On$, set $Y_r=P^\top Z_rQ$.
Then $\sum_rY_r^\top Y_r=I_n$ and $\sum_rY_rY_r^\top=I_n$.
Define $D=(d_{ij})$ by $d_{ij}=\sum_r(Y_r)_{ij}^2$.
The first identity gives unit column sums for $D$, and the second gives unit row sums.
Hence $D$ is doubly stochastic.

As in the proof of Lemma~\ref{lem:components}, choose $P$ to diagonalize $H$ and $Q$ to diagonalize $K$.
The same rearrangement argument gives
\[
 \ell\le \sum_r s(Z_r)=\sum_{i,j}h_i\kappa_jd_{ij}\le u.
\]

To bound the skew-symmetric component, take $P=P_S$ and $Q=Q_T$ in the definitions of $Y_r$ and $D$.
For $1\le i,j\le m$, let $Y_r^{ij}$ denote the $2\times2$ submatrix in block row $i$ and block column $j$ of $Y_r$.
For any real $2\times2$ matrix $R$,
\[
 \tr(J_2RJ_2R^\top)=-2\det R,\qquad 2|\det R|\le\|R\|_F^2.
\]
By block multiplication and the trace identity above,
\[
 k(Z_r)=-2\sum_{i,j=1}^{m}\alpha_i\beta_j\det Y_r^{ij}.
\]
Let $\widehat\alpha$ and $\widehat\beta$ denote the singular value vectors of $S$ and $T$, respectively, obtained by repeating each canonical parameter twice and appending a zero if $n$ is odd.
Applying the determinant bound to each block and then using the rearrangement inequality gives
\[
 \left|\sum_r k(Z_r)\right|
 \le \sum_{i,j=1}^m\alpha_i\beta_j\sum_r\|Y_r^{ij}\|_F^2
 =\sum_{a,b=1}^n\widehat\alpha_a\widehat\beta_b d_{ab}
 \le\sum_{i=1}^n\widehat\alpha_i\widehat\beta_i=v.
\]
Adding the bounds for the two components gives~\eqref{SDPbounds}.
For each component, the rank-one lifts of the orthogonal matrices constructed in the proof of Lemma~\ref{lem:components} attain the corresponding bounds.
\end{proof}

\section{Strong NP-hardness for nonsymmetric matrices}\label{sec:hardness}

We establish the strong NP-hardness of~\eqref{P} by a reduction from unweighted Max-Cut~\cite{GJ1979}.
Each cut of a graph can be represented by a diagonal sign matrix.
We choose the symmetric component so that its maximizers are precisely the diagonal sign matrices and use the skew-symmetric component to encode the cut size.
The key step in the reduction is to bound the increase in the optimal value when the feasible set is enlarged from the set of diagonal sign matrices to the entire orthogonal group.

\begin{lemma}[Variation of the two components]\label{lem:sign-distance}
Let $D=\Diag(1,\ldots,n)$.
For $X=(x_{ij})\in\On$, choose $Q=\Diag(\sigma_1,\ldots,\sigma_n)$ with $\sigma_i\in\{-1,1\}$ and $\sigma_i x_{ii}=|x_{ii}|$.
Then, with $d=\|X-Q\|_F$,
\begin{equation}\label{distance-bound}
 \tr(D^2)-\tr(DXDX^\top)
 =\frac12\|DX-XD\|_F^2\ge\frac14d^2.
\end{equation}

Moreover, for arbitrary $S,T\in\R^{n\times n}$ and $X,Q\in\On$,
\begin{equation}\label{lip}
 |\tr(SXTX^\top)-\tr(SQTQ^\top)|
 \le 2\|S\|_F\|T\|_2\|X-Q\|_F,
\end{equation}
where $\|\cdot\|_2$ denotes the spectral norm.
\end{lemma}
\begin{proof}
The equality in~\eqref{distance-bound} follows by expanding $\|DX-XD\|_F^2$ and using the orthogonality of $X$.
Since $\sigma_i x_{ii}=|x_{ii}|$ and $\|DX-XD\|_F^2=\sum_{i,j}(i-j)^2 x_{ij}^2$, we have
\[
 d^2=2\sum_i(1-|x_{ii}|)\le 2\sum_i(1-x_{ii}^2)
 =2\sum_{i\ne j}x_{ij}^2\le 2\|DX-XD\|_F^2.
\]
This proves~\eqref{distance-bound}.

To prove~\eqref{lip}, write
\[
 XTX^\top-QTQ^\top=(X-Q)TX^\top+QT(X-Q)^\top.
\]
By the orthogonality of $X$ and $Q$, the Frobenius norm of the left-hand side is at most $2\|T\|_2\|X-Q\|_F$.
Taking the Frobenius inner product with $S^\top$ and applying the Cauchy--Schwarz inequality gives~\eqref{lip}.
\end{proof}

\begin{theorem}[Strong NP-hardness]\label{thm:hardness}
Given nonsymmetric integer matrices $A,B\in\mathbb Z^{n\times n}$ and an integer $\tau$, it is strongly NP-hard to decide whether there exists an $X\in\On$ such that $\tr(AXBX^\top)\ge\tau$.
Moreover, for every fixed $\delta>0$, approximating the optimal value of~\eqref{P} to within an additive error of $\delta$ is NP-hard even when the entries of $A$ and $B$ are bounded in absolute value by a polynomial in $n$.
\end{theorem}
\begin{proof}
Given a simple undirected graph $G=(\{1,\ldots,n\},E)$ and an integer $0\le r\le |E|$, the decision version of unweighted Max-Cut asks whether $G$ has a cut of size at least $r$.
We may assume that $E\ne\varnothing$.
A sign vector $\sigma\in\{-1,1\}^n$ partitions the vertices by sign, giving a cut of size
$c(\sigma)=\frac12\sum_{\{i,j\}\in E}(1-\sigma_i\sigma_j)$.
Write $c(G)=\max_\sigma c(\sigma)$.

We first encode the cut size in the skew-symmetric component.
For skew-symmetric matrices $S,T$ and $Q=\Diag(\sigma)$,
\[
 k(Q)=\tr(SQTQ^\top)=-2\sum_{i<j}S_{ij}T_{ij}\sigma_i\sigma_j.
\]
Comparing this expression with $c(\sigma)$ suggests choosing $S_{ij}T_{ij}$ to be one on edges and zero elsewhere.
Accordingly, for $i<j$, set
\[
 S_{ij}=
 \begin{cases}
 1,&\{i,j\}\in E,\\
 0,&\{i,j\}\notin E,
 \end{cases}
 \qquad T_{ij}=1.
\]
Then $k(Q)=4c(\sigma)-2|E|$.

We now choose the symmetric component to take the same value on all diagonal sign matrices and to penalize deviations from this set.
In view of~\eqref{distance-bound}, let $D=\Diag(1,\ldots,n)$ and set
\begin{equation}\label{cutinput}
 A=MD+S,\qquad B=D+T,
\end{equation}
where $M$ is a positive integer to be chosen.
By~\eqref{split}, $f(X)=M\tr(DXDX^\top)+k(X)$.
For every diagonal sign matrix $Q$, we have $QDQ^\top=D$, so the symmetric component has the constant value $M\tr(D^2)$. Thus
\begin{equation}\label{cutvalue}
 V:=\max_\sigma f(\Diag(\sigma))=M\tr(D^2)-2|E|+4c(G).
\end{equation}

To bound $p_+-V$, fix $X\in\On$ and choose $Q$ as in Lemma~\ref{lem:sign-distance}.
Let $d=\|X-Q\|_F$.
By~\eqref{distance-bound}, the symmetric component decreases by at least $Md^2/4$ in passing from $Q$ to $X$.
By~\eqref{lip}, the skew-symmetric component increases by at most $2n^2d$, since $\|S\|_F\le n$ and $\|T\|_2\le\|T\|_F\le n$.
Combining these estimates with $f(Q)\le V$ gives
\[
 f(X)-V\le f(X)-f(Q)\le -\frac M4 d^2+2n^2d\le\frac{4n^4}{M}.
\]

Since every diagonal sign matrix is orthogonal, we have $0\le p_+-V\le 4n^4/M$.
To recover the integer $V$ by rounding $p_+$ down, it suffices to make this upper bound less than one.
Taking $M=4n^4+1$, we obtain
\begin{equation}\label{cutgap}
 V\le p_+<V+1,\qquad\text{and hence}\qquad \lfloor p_+\rfloor=V.
\end{equation}

Choose $\tau=M\tr(D^2)-2|E|+4r-2$, midway between the two values obtained by substituting $r-1$ and $r$ for $c(G)$ in~\eqref{cutvalue}.
By~\eqref{cutvalue} and~\eqref{cutgap},
\[
 c(G)\ge r\ \Longrightarrow\ p_+\ge \tau+2,\qquad
 c(G)\le r-1\ \Longrightarrow\ p_+<\tau-1.
\]
Since $c(G)$ is an integer,
\begin{equation}\label{decision}
 c(G)\ge r\quad\Longleftrightarrow\quad
 \exists\, X\in\On,\quad \tr(AXBX^\top)\ge\tau.
\end{equation}

Both $A$ and $B$ are nonsymmetric since $E\ne\varnothing$.
Their entries are bounded in absolute value by $Mn$, and $|\tau|\le Mn^3+2n^2+2$.
The construction of $A,B,\tau$ from $G,r$ takes polynomial time.
Hence~\eqref{decision} establishes strong NP-hardness.

Finally, fix $\delta>0$ and choose a positive integer $a\ge\delta$.
Replace $A$ and $\tau$ by $aA$ and $a\tau$, respectively.
The bounds on $p_+$ in the two cases give $|ap_+-a\tau|>a\ge\delta$.
Consequently, for any estimate $\widetilde p$ satisfying $|\widetilde p-ap_+|\le\delta$, we have $c(G)\ge r$ if and only if $\widetilde p\ge a\tau$.
Since $a$ is independent of $n$, all input integers remain polynomially bounded.
\end{proof}

\begin{corollary}[Well-conditioned symmetric parts]\label{cor:boundary}
For every fixed $\varepsilon>0$, the conclusions of Theorem~\ref{thm:hardness} remain valid even when the symmetric parts of $A$ and $B$ are both positive definite and have spectral condition numbers less than $1+\varepsilon$.
\end{corollary}
\begin{proof}
Fix a positive integer $b>1/\varepsilon$ and replace $D$ in~\eqref{cutinput} by $D_b=bnI_n+D$.
The symmetric parts of $A$ and $B$ are then $MD_b$ and $D_b$, respectively.
Both are positive definite and have spectral condition number
$(bn+n)/(bn+1)<1+1/b<1+\varepsilon$.
For every $X\in\On$,
\[
 M\tr(D_bXD_bX^\top)=M\tr(DXDX^\top)+M\bigl(2bn\tr D+b^2n^3\bigr).
\]
Thus all feasible objective values increase by the same integer.
Shifting the threshold $\tau$ by this amount preserves both the equivalence in~\eqref{decision} and the gaps on either side of the threshold.
Since $b$ is independent of $n$, all input integers remain polynomially bounded, and the argument for additive approximation applies unchanged.
\end{proof}

The reduction in Theorem~\ref{thm:hardness} uses the same matrix $B_n=D+T$ for every graph on $n$ vertices.
Thus, problem~\eqref{P} remains strongly NP-hard even when $B=B_n$ is prescribed for each $n$.

For $B\in\R^{n\times n}$, let $\mathcal C(B)=\operatorname{conv}\{XBX^\top:X\in\On\}$ denote the convex hull of its orthogonal similarity orbit.
For symmetric $B$, Xia~\cite{Xia2013} obtained a semidefinite representation of $\mathcal C(B)$.
Since a linear functional has the same maximum over a compact set and its convex hull,
\[
 \max_{Z\in\mathcal C(B_n)}\tr(AZ)=\max_{X\in\On}\tr(AXB_nX^\top).
\]
It follows that linear optimization over the family of convex sets $\mathcal C(B_n)$ is strongly NP-hard.

\section[A deterministic spectral algorithm with a two-thirds range guarantee]{A deterministic spectral algorithm\\with a two-thirds range guarantee}\label{sec:algorithm}

By Lemma~\ref{lem:components}, spectral decompositions yield a maximizer of each component of $f$.
A natural way to approximate~\eqref{P} is therefore to select a maximizer of each component and return the one with the larger value of $f$.
The quality of the resulting approximation depends on the choice of maximizers.
A component can have several maximizers at which the other component takes different values.
In the reduction of Theorem~\ref{thm:hardness}, for example, every diagonal sign matrix maximizes $s$, yet the value of $k$ varies with the size of the corresponding cut.

Let
\[
 \mathcal X_s=\{X\in\On:s(X)=u\},\qquad
 \mathcal X_k=\{X\in\On:k(X)=v\},
\]
and define
\begin{equation}\label{bestcomponent}
 q_{\mathrm c}=\max\{f(X):X\in\mathcal X_s\cup\mathcal X_k\}.
\end{equation}
We call any rule that returns a matrix in $\mathcal X_s\cup\mathcal X_k$ a \emph{spectral selection rule}.
Since both sets are nonempty and compact, $q_{\mathrm c}$ is the largest objective value attainable by such a rule.

In Section~\ref{sec:hardness}, we proved that maximizing $f$ over the entire orthogonal group is strongly NP-hard.
This remains true when we restrict the feasible set to $\mathcal X_s\cup\mathcal X_k$.
The following proposition, proved in Appendix~\ref{app:selection}, also covers each set separately.

\begin{proposition}[Strong NP-hardness of optimal selection]\label{prop:selection}
Given nonsymmetric integer matrices $A,B\in\mathbb Z^{n\times n}$ and an integer $\tau$, deciding whether $q_{\mathrm c}\ge\tau$ is strongly NP-hard.
The same holds if the union in~\eqref{bestcomponent} is replaced by either $\mathcal X_s$ or $\mathcal X_k$.
\end{proposition}

Proposition~\ref{prop:selection} shows that maximizing either component over the set of maximizers of the other is strongly NP-hard.
If we maximize one component but relax the optimality requirement on the other, can we exploit the spectral structure of $s$ and $k$ to obtain a uniform range guarantee for~\eqref{P}?

If $R\in\On$ satisfies $R^\top HR=H$, then $s(RX)=s(X)$, whereas $k(RX)$ may vary with $R$.
Similarly, $R^\top SR=S$ implies $k(RX)=k(X)$.
These transformations allow us to control one component while keeping the other at its maximum.

\begin{lemma}[Selection of component optimizers]\label{lem:candidates}
There exist orthogonal matrices $X_0,X_+,X_-$ such that $X_0$ maximizes $s$, $X_+$ and $X_-$ respectively maximize and minimize $k$, and
\begin{equation}\label{candidate-bounds}
 f(X_0)\ge u,\qquad f(X_+)-f(X_-)\ge 2v.
\end{equation}
Given the spectral decompositions in Lemma~\ref{lem:components}, these matrices can be constructed deterministically in $O(n^3)$ arithmetic operations and comparisons.
\end{lemma}
\begin{proof}
Let $P,Q$ be as in the proof of Lemma~\ref{lem:components} and set $X_s=PQ^\top$, so that $s(X_s)=u$.
Let $\sigma_1,\ldots,\sigma_n$ be independent uniform random signs and set~\mbox{$R_\sigma=P\Diag(\sigma_1,\ldots,\sigma_n)P^\top$}.
Since $R_\sigma^\top HR_\sigma=H$, we have $s(R_\sigma X_s)=u$ for every $\sigma$.
In the orthonormal basis given by $P$, the $(i,j)$ entry of $R_\sigma^\top SR_\sigma$ is $\sigma_i\sigma_j(P^\top SP)_{ij}$.
The diagonal entries vanish by skew-symmetry, and $\mathbb E[\sigma_i\sigma_j]=0$ for $i\ne j$.
Hence $\mathbb E_\sigma[R_\sigma^\top SR_\sigma]=0$, which gives $\mathbb E_\sigma[k(R_\sigma X_s)]=0$.
Some choice of signs therefore yields $X_0=R_\sigma X_s$ with $k(X_0)\ge0$ and $f(X_0)\ge u$.

For the second inequality in~\eqref{candidate-bounds}, let $Y$ be the maximizer of $k$ constructed in the proof of Lemma~\ref{lem:components}.
In the orthonormal basis given by the columns of $P_S$, let $J$ reverse the sign of the second coordinate in each nonzero two-dimensional block and act as the identity on $\ker S$.
Then $J^\top SJ=-S$, so $k(JY)=-v$ and
\[
 f(Y)-f(JY)=2v+s(Y)-s(JY).
\]
If $R\in\On$ satisfies $R^\top SR=S$, then $RY$ also maximizes $k$. Replacing $Y$ by $RY$ gives the desired difference of at least $2v$ provided that $s(RY)\ge s(JRY)$.

On each invariant plane corresponding to a nonzero block of $S$, choose a rotation through an angle drawn uniformly from $\{0,\pi/2,\pi,3\pi/2\}$.
If $\ker S\ne\{0\}$, choose either $I$ or $-I$ on the entire kernel with equal probability.
Make all these choices independently, and let $R$ denote the resulting orthogonal transformation.
Since $R^\top SR=S$, we have $k(RY)=v$ and $k(JRY)=-v$.
Setting $G=H-J^\top HJ$, we obtain
\[
 s(RY)-s(JRY)=\tr(R^\top GRYKY^\top).
\]

Partition $G$ according to the block structure of $R$.
The diagonal blocks of $R$ are independent and have mean zero. Hence every off-diagonal block of $\mathbb E_R[R^\top GR]$ vanishes.
Since $H$ is symmetric, so is each diagonal block $G_{ii}$ of $G$.
On each plane associated with a nonzero block of $S$, the reflection preserves the trace of the corresponding block of $H$, so $\tr(G_{ii})=0$.
Averaging over the four rotations on this plane gives
\[
 \tfrac12(G_{ii}+J_2^\top G_{ii}J_2)=\tfrac12\tr(G_{ii})I_2=0.
\]
The block of $G$ on $\ker S$ is zero because $J$ acts as the identity there.
Thus $\mathbb E_R[R^\top GR]=0$, and consequently
\begin{equation}\label{twirl}
 \mathbb E_R[s(RY)-s(JRY)]=0.
\end{equation}
It follows that some $R$ satisfies $s(RY)\ge s(JRY)$.
Taking $X_+=RY$ and $X_-=JRY$ gives the second inequality in~\eqref{candidate-bounds}.

To make both constructions deterministic, we apply the method of conditional expectations separately to $k(R_\sigma X_s)$ and $s(RY)-s(JRY)$.
If each sign $\sigma_i$ is viewed as a block of order one, then $R_\sigma$ and $R$ are both block diagonal in their respective bases.
In each construction, we fix the diagonal blocks in a prescribed order.
For the next block, we choose the transformation that maximizes the conditional expectation, breaking ties in a fixed order.
The current conditional expectation is the average of the possible next values, so choosing the largest of them cannot decrease it.
Since both initial expectations are zero, both final values are nonnegative.

To bound the cost of these choices, write
\[
 k(R_\sigma X_s)=\tr(R_\sigma^\top SR_\sigma X_sTX_s^\top).
\]
This identity and the trace formula for $s(RY)-s(JRY)$ show that we need only track the conditional means of $R_\sigma^\top SR_\sigma$ and $R^\top GR$.
We first express the fixed matrices in the orthonormal bases in which $R_\sigma$ and $R$ are block diagonal.
Once we have fixed the first $r$ diagonal blocks of the transformation, every block $(i,j)$ with $i,j\le r$ in the corresponding product is determined.
Each remaining off-diagonal block has conditional mean zero because at least one of the two transformations is still random, has mean zero, and is independent of the other.
For $i>r$, the diagonal block $(i,i)$ depends only on the $i$th transformation, so its conditional mean equals its unconditional mean, which is zero.

Thus only the blocks with $\max\{i,j\}=r$ affect the comparison at step $r$.
Each diagonal block admits at most four choices, all of which are signed permutation matrices.
For each choice, evaluating a block's contribution to the trace requires only permutations, sign changes, and a Frobenius inner product. The cost is proportional to the number of entries in the block.
Since each block enters the comparison at only one step, all choices together require $O(n^2)$ arithmetic operations and comparisons.
The changes of basis and the construction of $X_0,X_+,X_-$ require a constant number of $n\times n$ matrix multiplications, bringing the total cost to $O(n^3)$.
\end{proof}

Of the three matrices constructed in Lemma~\ref{lem:candidates}, $X_0$ and $X_+$ maximize $s$ and $k$, respectively.
The algorithm returns $X_0$ if $f(X_0)\ge f(X_+)$ and $X_+$ otherwise.
Denote the resulting solution by $\widehat X$ and set $q=f(\widehat X)=\max\{f(X_0),f(X_+)\}$.
We use $f(X_-)$ to bound the difference between $u+v$ and $q$ in the proof below.

\begin{theorem}[Two-thirds range guarantee]\label{thm:range}
The solution $\widehat X$ returned by the deterministic spectral algorithm satisfies
\begin{align}
 f(\widehat X)-p_-&\ge\tfrac23(p_+-p_-),\label{mainrange}\\
 f(\widehat X)-L&\ge\tfrac23(U-L).\label{mainSDP}
\end{align}
\end{theorem}
\begin{proof}
By~\eqref{candidate-bounds}, $q\ge u$ and $q-f(X_-)\ge 2v$. Hence
\[
 u+v-q\le v\le \tfrac12(q-f(X_-)).
\]
Rearranging and using Lemma~\ref{lem:SDPbounds} together with $f(X_-)\ge p_-$, we obtain
\begin{equation}\label{mixed}
 3q\ge 2(u+v)+f(X_-)\ge 2U+p_- .
\end{equation}
Inequalities~\eqref{mainrange} and~\eqref{mainSDP} follow from~\eqref{mixed} by using $p_+\le U$ and $L\le p_-$, respectively.
\end{proof}

The first inequality in~\eqref{mixed} also gives an a posteriori lower bound on both approximation ratios.
In particular, taking $\mathcal F=\{X_-\}$ in the following corollary gives $b=f(X_-)$.
Since $u$ and $v$ are obtained from the spectral decompositions and $X_-$ is constructed along with $X_+$, the bound in this case can be evaluated without solving a semidefinite program.

\begin{corollary}[An a posteriori lower bound]\label{cor:certificate}
Let $\mathcal F\subseteq\On$ contain $X_-$, and suppose that $f$ attains its minimum $b$ on $\mathcal F$.
If $b<u+v$, then
\begin{equation}\label{certificate}
 \frac{q-p_-}{p_+-p_-}\ge\frac{q-b}{u+v-b}\ge\frac23,\qquad
 \frac{q-L}{U-L}\ge\frac{q-b}{u+v-b}\ge\frac23.
\end{equation}
If $b=u+v$, then $\widehat X$ is optimal for~\eqref{P}.
\end{corollary}
\begin{proof}
By definition, $p_-\le b\le f(X_-)$.
The first inequality in~\eqref{mixed} therefore gives $3q\ge2(u+v)+b$.
If $b<u+v$, then $q-b\ge\tfrac23(u+v-b)>0$.
For either interval $[a,c]=[p_-,p_+]$ or $[a,c]=[L,U]$, we have $a\le b<q\le c\le u+v$, and hence
\[
 \frac{q-a}{c-a}\ge\frac{q-a}{u+v-a}\ge\frac{q-b}{u+v-b}\ge\frac23,
\]
where the second inequality follows from $(b-a)(u+v-q)\ge0$.

If $b=u+v$, then $b\le q\le p_+\le u+v$ gives $q=p_+$.
\end{proof}

\section{Sharpness for spectral selection rules}\label{sec:sharp}

The algorithm in Section~\ref{sec:algorithm} selects one maximizer of $s$ and one of $k$ and returns the candidate with the larger value of $f$.
Can we improve the uniform $2/3$ guarantee in Theorem~\ref{thm:range} by maximizing $f$ over the entire set $\mathcal X_s\cup\mathcal X_k$?
We show that the answer is no, even in dimension four.

\begin{theorem}[Sharpness]\label{thm:sharp}
For every $\varepsilon>0$, there exist nonsymmetric matrices $A,B\in\R^{4\times4}$ such that $p_-<p_+$ and
\begin{equation}\label{sharp}
 \frac23<\frac{q_{\mathrm c}-p_-}{p_+-p_-}<\frac23+\varepsilon,\qquad
 \frac23<\frac{q_{\mathrm c}-L}{U-L}<\frac23+\varepsilon .
\end{equation}
Moreover, both symmetric parts are positive definite with simple spectra, and each skew-symmetric part has two distinct positive canonical parameters.
\end{theorem}
\begin{proof}
We perturb an instance in which the two components have a common maximizer.
For $t\ge0$, let $A=H+S$ and $B=K+T$, where
\begin{equation}\label{example}
 \begin{aligned}
 H&=\Diag(1+4t,3t,2t,t),&\quad K&=\Diag(3t,t,1+4t,2t),\\
 S&=(1+t)J_2\oplus J_2,& T&=-\tfrac14 S .
 \end{aligned}
\end{equation}
For simplicity, we suppress the dependence of the objective values on $t$.
By Lemma~\ref{lem:components},
\begin{equation}\label{fouruv}
 u=1+8t+30t^2,\qquad v=1+t+\tfrac12t^2 .
\end{equation}

Write $\R^4=\R^2\oplus\R^2$ according to the block structure of $S$ in~\eqref{example}.
Consider the orthogonal matrix
\[
 E=\begin{pmatrix}0&I_2\\ I_2&0\end{pmatrix},
\]
which interchanges the two coordinate planes.
Direct calculation gives
\begin{equation}\label{fourhigh}
 s(E)=u-t^2,\qquad k(E)=v-\tfrac12t^2.
\end{equation}
At $t=0$, $E$ maximizes both components.
For $t>0$, $E$ belongs to neither $\mathcal X_s$ nor $\mathcal X_k$, yet $f(E)$ falls short of the upper bound $u+v$ by only $3t^2/2$.

Fix $t>0$. We show that $q_{\mathrm c}=u$ by maximizing $f$ separately over $\mathcal X_s$ and $\mathcal X_k$.

Since $H$ and $K$ have the same eigenvalues, $u=\tr(H^2)=\tr(K^2)$.
Hence, for every $X\in\mathcal O(4)$,
\begin{equation}\label{sloss}
 u-s(X)=\tfrac12\|HX-XK\|_F^2
 =\tfrac12\sum_{i,j=1}^4(H_{ii}-K_{jj})^2 x_{ij}^2.
\end{equation}
Thus $X\in\mathcal X_s$ if and only if $HX=XK$, or equivalently, $(H_{ii}-K_{jj})x_{ij}=0$ for all $i,j$.
The four eigenvalues of $H$ are distinct, so orthogonality forces $X$ to have the form
\[
 X=\begin{pmatrix}
 0&0&\pm1&0\\ \pm1&0&0&0\\0&0&0&\pm1\\0&\pm1&0&0
 \end{pmatrix}.
\]
Under the block partition induced by $S$, each $2\times2$ block of $X$ contains exactly one nonzero entry and therefore has zero determinant.
Applying the determinant identity in the proof of Lemma~\ref{lem:SDPbounds} gives $k(X)=0$. Thus
\begin{equation}\label{four-s}
 f(X)=u,\qquad X\in\mathcal X_s .
\end{equation}

For the skew-symmetric component, the identities $T=-S/4$ and $v=\|S\|_F^2/4$ give
\begin{equation}\label{kloss}
 k(X)=\tfrac14\ip{S}{XSX^\top},\qquad
 v-k(X)=\tfrac18\|SX-XS\|_F^2.
\end{equation}
Hence $X\in\mathcal X_k$ if and only if $SX=XS$.
Every such $X$ also commutes with $-S^2=(1+t)^2I_2\oplus I_2$ and therefore preserves its eigenspaces.
Since $(1+t)^2\ne1$, these eigenspaces are precisely the two coordinate planes.
Hence $X=X_1\oplus X_2$ for some $X_1,X_2\in\mathcal O(2)$.

On each plane, the diagonal entries of both $H$ and $K$ are in decreasing order.
Applying Lemma~\ref{lem:components} separately to the two planes yields $s(X)\le s(I_4)=5t+25t^2$.
Since $I_4\in\mathcal X_k$,
\begin{equation}\label{four-k}
 \max_{X\in\mathcal X_k}f(X)=s(I_4)+v.
\end{equation}
By~\eqref{fouruv}, $u-s(I_4)-v=2t+\tfrac92t^2>0$.
Equations~\eqref{four-s} and~\eqref{four-k} therefore imply $q_{\mathrm c}=u$.
Since $u\le q\le q_{\mathrm c}$, we obtain
\begin{equation}\label{fourbest}
 q=q_{\mathrm c}=u.
\end{equation}

It remains to bound the endpoints of the two ranges.
Note that $s(I_4)=5t+25t^2\to0$ as $t\downarrow0$, whereas $k(I_4)=v$.
To preserve the value of $s$ and reverse the sign of $k$, we take $D_0=\Diag(1,-1,1,-1)$, which changes the sign of the second coordinate in each plane.
Then $s(D_0)=s(I_4)$ and $k(D_0)=-v$.

Since $H$ and $K$ are positive definite, $\ell\ge0$.
Combining Lemma~\ref{lem:SDPbounds} with~\eqref{fourhigh} and the value of $f(D_0)$ yields
\begin{equation}\label{fourinterval}
 -v\le L\le p_-\le s(I_4)-v,\qquad
 u+v-\tfrac32t^2\le p_+\le U\le u+v.
\end{equation}

The inequality $f(I_4)-f(D_0)=2v>0$ ensures that $p_+>p_-$.
Moreover, $f(I_4)<u$, so
\[
 3q_{\mathrm c}=3u>2u+f(I_4)=2(u+v)+f(D_0)\ge2U+p_-.
\]
It follows that both ratios in~\eqref{sharp} are strictly greater than $2/3$.

As $t\downarrow0$, equations~\eqref{fourbest} and~\eqref{fourinterval} give $L,p_-\to-1$, $U,p_+\to2$, and $q_{\mathrm c}\to1$.
Consequently,
\begin{equation}\label{four-limit}
 \lim_{t\downarrow0}\frac{q_{\mathrm c}-p_-}{p_+-p_-}
 =\lim_{t\downarrow0}\frac{q_{\mathrm c}-L}{U-L}=\frac23 .
\end{equation}
Taking $t>0$ sufficiently small completes the proof.
\end{proof}

\begin{remark}[Role of the perturbation]
At $t=0$ in~\eqref{example}, $E\in\mathcal X_s\cap\mathcal X_k$, so $q_{\mathrm c}(0)=2$, whereas $\lim_{t\downarrow0}q_{\mathrm c}(t)=1$.
Although the maxima of $s$, $k$, and $f$ vary continuously with $t$, the change in the sets of component maximizers makes $q_{\mathrm c}$ discontinuous at $t=0$.
\end{remark}

Together, Theorems~\ref{thm:range} and~\ref{thm:sharp} establish that $2/3$ is the best uniform guarantee attainable by spectral selection rules under either measure.

\section{Consequences and discussion}\label{sec:discuss}

We derive several consequences of the approximation bounds in Section~\ref{sec:algorithm} and revisit the construction in Section~\ref{sec:sharp} to discuss whether the approximation guarantee can be improved beyond the class of spectral selection rules.

Let $g(X)=\|A^\top-XBX^\top\|_F^2$ and denote its minimum and maximum over $\On$ by $g_-$ and $g_+$, respectively.
By~\eqref{procrustes}, $g(X)-g_-=2(p_+-f(X))$ and $g_+-g_-=2(p_+-p_-)$.
Thus, the solution $\widehat X$ in Theorem~\ref{thm:range} satisfies
\begin{equation}\label{fit}
 g(\widehat X)-g_-\le \tfrac13(g_+-g_-).
\end{equation}

The constant $\|A\|_F^2+\|B\|_F^2$ in~\eqref{procrustes} cancels when taking differences in~\eqref{fit}.
The relaxation gaps $U-p_+$ and $p_--L$ are likewise invariant under additive shifts of the objective.
Indeed, replacing $A$ by $A+cI_n$ adds $c\tr(B)$ to every feasible value of~\eqref{P}. By the first identity in~\eqref{factors}, it adds the same constant to every value of the relaxation.

The bound $3q\ge 2U+p_-$ in~\eqref{mixed} involves the upper endpoint of the relaxed range and the lower endpoint of the feasible range.
We use it to bound both relaxation gaps in terms of the length of the feasible range and to quantify their effect on the approximation guarantees.

\begin{corollary}[Relaxation gaps and approximation guarantees]\label{cor:gaps}
The extrema of~\eqref{P} and its semidefinite relaxation satisfy
\begin{equation}\label{gaps}
 0\le U-p_+\le\tfrac12(p_+-p_-),\qquad
 0\le p_--L\le\tfrac12(p_+-p_-).
\end{equation}
If $p_+>p_-$, the objective value $q$ returned by the algorithm in Section~\ref{sec:algorithm} satisfies
\begin{equation}\label{improvements}
 \frac{q-p_-}{p_+-p_-}\ge\frac23+\frac{2(U-p_+)}{3(p_+-p_-)},\qquad
 \frac{q-L}{U-L}\ge\frac23+\frac{p_--L}{3(U-L)}.
\end{equation}
\end{corollary}
\begin{proof}
By~\eqref{mixed} and the feasibility of $\widehat X$, we have $2U+p_-\le3q\le3p_+$. Rearranging gives $U-p_+\le(p_+-p_-)/2$.
Applying the same argument to $-f$ and using $L\le p_-\le p_+\le U$ gives~\eqref{gaps}.
For $p_+>p_-$, substituting $q\ge(2U+p_-)/3$ into the two approximation ratios yields~\eqref{improvements}.
\end{proof}

By Corollary~\ref{cor:gaps}, the approximation ratio relative to the feasible range is strictly greater than $2/3$ whenever $U>p_+$.
Similarly, the ratio relative to the relaxed range is strictly greater than $2/3$ whenever $L<p_-$.
Since $q_{\mathrm c}\ge q$, the bounds in~\eqref{improvements} also hold with $q_{\mathrm c}$ in place of $q$.
Moreover,~\eqref{gaps} implies $U-L\le2(p_+-p_-)$.
Thus, whether we use $q$ or $q_{\mathrm c}$, any sequence of instances along which both ratios tend to $2/3$ must satisfy
\begin{equation}\label{necessary}
 \frac{U-p_+}{p_+-p_-}\longrightarrow0,\qquad
 \frac{p_--L}{p_+-p_-}\longrightarrow0.
\end{equation}

For the family of $4\times4$ instances constructed in Section~\ref{sec:sharp},~\eqref{fourinterval} shows that even the absolute relaxation gaps at both endpoints tend to zero as $t\downarrow0$.
Yet even the best choice from $\mathcal X_s\cup\mathcal X_k$ incurs a loss that tends to one.
Indeed, by~\eqref{fourbest} and~\eqref{fourinterval},
\[
 \lim_{t\downarrow0}(p_+-q_{\mathrm c})=1.
\]

In contrast, the matrix $E$ that interchanges the two coordinate planes maximizes neither component for $t>0$, but by~\eqref{fourhigh} and $p_+\le u+v$,
\[
 0\le p_+-f(E)\le\tfrac32 t^2.
\]

This observation suggests relaxing the requirement that a candidate maximize one of the two components exactly.
Can one exploit the joint structure of $s$ and $k$ to obtain a uniform range guarantee strictly better than $2/3$ in polynomial time?

\par\medskip
\needspace{5\baselineskip}
\noindent\textbf{Statement.} The authors used generative AI tools to assist with manuscript preparation, proof checking and refinement, and the formalization of selected arguments in Lean 4. The authors take full responsibility for the content of this paper.

\appendix
\needspace{12\baselineskip}
\section{Multiplicative and range guarantees}\label{app:raw}

\begin{proposition}\label{prop:raw}
Let $p_+$ and $U$ denote the maximum values of~\eqref{P} and its semidefinite relaxation, respectively.
For every $\gamma>0$, there exist nonsymmetric matrices $A,B\in\R^{3\times3}$ such that
\[
 0<p_+<\gamma U.
\]
\end{proposition}
\begin{proof}
By the translation property of the objective, it suffices to construct a pair of nonsymmetric matrices of order three satisfying $U>p_+$ and $\tr(B)\ne0$.

Apply the reduction in Theorem~\ref{thm:hardness} to the complete graph $G=K_3$.
Let
\[
 D=\Diag(1,2,3),\qquad S=\begin{pmatrix}0&1&1\\-1&0&1\\-1&-1&0\end{pmatrix},
\]
and take $M=4\cdot3^4+1$, $A=MD+S$, and $B=D+S$.
Since the maximum cut size of $K_3$ is two,~\eqref{cutvalue} and~\eqref{cutgap} give
\[
 14M+2\le p_+<14M+3.
\]

To obtain a lower bound on $U$, replace the three diagonal signs by unit vectors.
For any three unit vectors $z_1,z_2,z_3\in\R^2$, set
\[
 Z_r=\Diag\bigl((z_1)_r,(z_2)_r,(z_3)_r\bigr),\qquad r=1,2.
\]
Since $\|z_i\|=1$ for every $i$, the matrices $Z_1,Z_2$ satisfy both constraints in~\eqref{factors}. Thus
\[
 U\ge\sum_{r=1}^2\tr(AZ_rBZ_r^\top)
 =14M-2\sum_{i<j}z_i^\top z_j
 =14M+3-\Bigl\|\sum_{i=1}^3 z_i\Bigr\|^2.
\]
Choosing the three unit vectors at pairwise angles of $120^\circ$ gives $z_1+z_2+z_3=0$, and hence $U\ge14M+3$.
Thus $p_+<14M+3\le U$.

For $\delta>0$, replace $A$ by $A+\tfrac16(\delta-p_+)I_3$. Since $\tr(B)=6$, the new maxima are $\delta$ and $\delta+U-p_+$, respectively.
Since $U-p_+>0$, their ratio satisfies
\[
 0<\frac{\delta}{\delta+U-p_+}\longrightarrow0\qquad(\delta\downarrow0).
\]
Taking $\delta>0$ sufficiently small proves the claim.
\end{proof}

As the proof of Proposition~\ref{prop:raw} illustrates, an additive shift of the objective can change $p_+/U$ while leaving $f(X)-L$ and $U-L$ unchanged.
By semidefinite duality, $f(X)-L$ agrees on $\On$ with a positive semidefinite quadratic form.
We use this representation to translate the multiplicative guarantee of Cory-Wright and Pauphilet~\cite[Theorem~3]{CWP2026} into a range guarantee.

For square matrices, the relaxation in~\cite[equation~(9)]{CWP2026} has feasible set $\mathcal W_n$.
Partition $W$ into blocks $W^{(i,j)}$ of order $n$.
The constraints in that relaxation are $W\succeq0$ and
\[
 \tr(W^{(i,j)})=\delta_{ij},\qquad \sum_{i=1}^n W^{(i,i)}\preceq I_n.
\]
By the trace constraints, both sides of the matrix inequality have trace $n$. The slack is positive semidefinite with trace zero, so equality holds.

Write~\eqref{SDPconstraints} as $\mathcal A(W)=b$.
The minimum in~\eqref{SDPendpoints} is finite and $I_{n^2}/n$ is strictly feasible.
By Slater's theorem, there is a dual optimal solution $y^*$ satisfying
\[
 C_0:=C-\mathcal A^*y^*\succeq0,\qquad \ip{b}{y^*}=L.
\]
Thus, for every $W\in\mathcal W_n$,
\[
 \ip{C_0}{W}=\ip{C}{W}-\ip{y^*}{\mathcal A(W)}=\ip{C}{W}-L.
\]
In particular, for $X\in\On$ and $x=\vecop(X)$, we have $x^\top C_0x=f(X)-L$.

Replacing $C$ by $C_0$ shifts the maximum of the relaxation from $U$ to $U-L$ without changing the set of maximizers.
For a fixed optimal solution of the relaxation, the rounding step in~\cite[Algorithm~2]{CWP2026} does not depend on the objective matrix.
Applying the dimension-independent bound in~\cite[Theorem~3]{CWP2026} to $C_0$ shows that the resulting random orthogonal matrix $X$ satisfies
\[
 \mathbb E[f(X)]-L\ge\tfrac13(U-L).
\]
The dimension-dependent bounds in~\cite[Proposition~5 and Theorem~D.1]{CWP2026} carry over in the same way.

Our deterministic spectral algorithm exploits the two-sided trace structure of~\eqref{P} to achieve a $2/3$ guarantee relative to the same range $[L,U]$ without solving the semidefinite relaxation (see~\eqref{mainSDP}).

\needspace{12\baselineskip}
\section{Proof of Proposition~\ref{prop:selection}}\label{app:selection}

For $\mathcal X_s$ and $\mathcal X_s\cup\mathcal X_k$, we use the reduction in Theorem~\ref{thm:hardness}.
By~\eqref{distance-bound}, $X\in\mathcal X_s$ if and only if $DX=XD$.
Since $D$ has distinct diagonal entries, $\mathcal X_s$ consists precisely of the diagonal sign matrices.
It follows from~\eqref{cutvalue} and~\eqref{cutgap} that
\[
 \max_{X\in\mathcal X_s} f(X)=V\le q_{\mathrm c}\le p_+<V+1.
\]
For the threshold $\tau$ in that reduction, each of the inequalities $V\ge\tau$ and $q_{\mathrm c}\ge\tau$ is equivalent to $c(G)\ge r$.
The bounds on the input integers remain unchanged.

For the restriction to $\mathcal X_k$, we reverse the roles of the two components in the reduction of Theorem~\ref{thm:hardness}.
Since $k$ is constant on $\mathcal X_k$, we encode the cut size in $s$.
We assign a coordinate plane to each vertex and choose $k$ so that its maximizers preserve each of these planes.

Let $G=(\{1,\ldots,m\},E)$ be an unweighted simple graph.
Set $n=2m$, $a_i=e_{2i-1}\in\R^n$, and $a=\sum_{i=1}^m a_i$.
Take $A=H+S$ and $B=K+T$, where
\[
 S=\bigoplus_{i=1}^m iJ_2,\qquad T=-S,\qquad
 H=-\sum_{\{i,j\}\in E}(a_i a_j^\top+a_j a_i^\top),\qquad K=aa^\top.
\]
Since $T=-S$, we have $v=\|S\|_F^2$ and $v-k(X)=\tfrac12\|SX-XS\|_F^2$.
Every $X\in\mathcal X_k$ therefore commutes with $S$ and hence with $-S^2=\bigoplus_{i=1}^m i^2I_2$.
Thus $X$ preserves each eigenspace $\operatorname{span}\{e_{2i-1},e_{2i}\}$ of $-S^2$.
It follows that $z_i:=a_i^\top Xa=a_i^\top Xa_i\in[-1,1]$ and
\[
 s(X)=(Xa)^\top H(Xa)=-2\sum_{\{i,j\}\in E}z_iz_j.
\]
The right-hand side is affine in each $z_i$ separately and therefore attains its maximum over $[-1,1]^m$ at a vertex.
For each vertex $\sigma\in\{-1,1\}^m$, the matrix $X=\bigoplus_{i=1}^m\sigma_i I_2$ belongs to $\mathcal X_k$ and gives $z=\sigma$.
Hence
\[
 \max_{X\in\mathcal X_k} f(X)=v-2|E|+4c(G).
\]
For an integer $0\le r\le |E|$, set $\tau=v-2|E|+4r$.
Then $\max_{X\in\mathcal X_k}f(X)\ge\tau$ if and only if $c(G)\ge r$.
Since $v=2\sum_{i=1}^m i^2$, all input integers are polynomially bounded in $n$, and the construction takes polynomial time.\hfill$\square$

\end{document}